\documentclass[11pt]{article}

\usepackage[T1]{fontenc}
\usepackage{lmodern}
\usepackage[margin=1in]{geometry}
\usepackage{amsmath,amssymb,amsthm}
\usepackage[hidelinks]{hyperref}

\newtheorem{theorem}{Theorem}[section]
\newtheorem{proposition}[theorem]{Proposition}
\newtheorem{lemma}[theorem]{Lemma}
\newtheorem{corollary}[theorem]{Corollary}

\newcommand{\E}{\mathbb E}
\newcommand{\R}{\mathbb R}
\newcommand{\Z}{\mathbb Z}
\newcommand{\F}{\mathcal F}
\DeclareMathOperator{\Cov}{Cov}
\DeclareMathOperator{\Var}{Var}
\DeclareMathOperator{\diag}{diag}

\title{Functional Central Limit Theorems for\\
Multivariate Nonlinear Hawkes Processes}
\author{%
  Zailei Cheng\thanks{\href{mailto:zaileicheng@hotmail.com}{\nolinkurl{zaileicheng@hotmail.com}}}
  \qquad
  Haixu Wang\thanks{Corresponding author.
    \href{mailto:hwang@math.fsu.edu}{\nolinkurl{hwang@math.fsu.edu}}}\\[0.4em]
  \normalsize Florida State University}
\hypersetup{pdfauthor={Zailei Cheng and Haixu Wang}}
\date{}

\begin{document}
\maketitle

\begin{abstract}
We prove a joint functional central limit theorem for the component
counts of a multivariate nonlinear Hawkes process with integrable,
possibly signed kernels. Under a Lipschitz spectral-radius condition,
the result holds in stationarity and from an empty history, with each
process centered by its own mean. We show that a uniform positive lower
bound on each intensity function makes the limiting covariance
positive definite.
For an empty history we bound the deterministic error from centering
at the stationary mean by an integrated kernel tail. The resulting
tail condition is necessary and sufficient for nonnegative kernels
and intensity functions with positive baseline rates and a uniform
positive lower slope on reachable arguments. A bivariate example
with a bounded nonlinear intensity exhibits a square-root drift at
the critical power-law exponent.
\end{abstract}

\section{Introduction}
\label{sec:intro}

Hawkes~\cite{Hawkes1971} introduced self-exciting and mutually
exciting point processes. In the classical linear model, a type-\(j\)
event at time \(s\) adds \(h_{ij}(t-s)\ge0\) to the conditional
intensity of type \(i\) at time \(t>s\). The intensity is the sum
of a baseline rate and these contributions from past events.
In the nonlinear model, a function of this sum determines the
intensity, and signed kernels allow past events to increase or
decrease the input to that function.
We study the joint fluctuations of the component counts as the
observation horizon \(T\) grows with the number of components \(d\)
held fixed. We consider both a process in stationarity and one
started with an empty history. For the
second process, the difference between its mean count and the
stationary centering can be as large as the fluctuations themselves.

Due to the self- and mutually-exciting property, the Hawkes process exhibits the clustering effect which makes it popular in various domains of applications. 
The applications of Hawkes processes include but not limited to modeling earthquake and aftershock
sequences~\cite{Ogata1988}, high-frequency asset price
movements~\cite{BacryEtAl2013}, and correlations in neuronal spike
trains~\cite{KruminEtAl2010}.

For linear multivariate Hawkes processes, Bacry et
al.~\cite{BacryEtAl2013} proved a functional central limit theorem (FCLT) centered by the
actual mean and
obtained stationary centering from an empty history under a
kernel half-moment condition. 
Bordenave and Torrisi \cite{BT07} established
large deviations for univariate linear Hawkes processes and
Karim et al. \cite{Karim2025} obtained large deviations for multivariate linear Hawkes processes.
Zhu \cite{Zhu13MD} obtained a moderate deviation principle for linear univariate Hawkes processes
and Yao \cite{Yao2018} extended it to the multivariate case.
Horst and Xu~\cite[Theorem~2.9]{HorstXu2026}
identified a weaker threshold and a critical square-root drift in
the univariate linear model.
Boly et al.~\cite[Proposition~3.1]{BolyCheyssonNguyen2023} used
strong mixing to prove an FCLT for weighted linear Hawkes counts.
Tang et al.~\cite{TangEtAl2026} studied the spectral empirical
process of a stationary linear multivariate Hawkes process. 
When the baseline intensity is large, 
Gao and Zhu~\cite{XGZ18S} obtained an FCLT
and studied the applications to an infinite-server queue.
In a
large-population regime, Heesen and Stannat~\cite{HeesenStannat2021}
proved an FCLT for the average activity in a network of nonlinear
Hawkes processes as the number of components grows.

For a univariate nonlinear Hawkes process, 
Zhu~\cite{Zhu2013} proved an FCLT
under
monotonicity and a first-moment condition on the kernel.
Zhu~\cite{Zhu14} proved a process-level large deviation principle
and studied the rate function for exponential kernels and sums of
exponential kernels in~\cite{Zhu15}. Wang and Zhu~\cite{WZ26}
obtained a moderate deviation principle.
For multivariate nonlinear Hawkes processes, Br\'emaud and Massouli\'e~\cite[Theorem~7]{BremaudMassoulie1996}
established existence and uniqueness of a stationary law with
finite mean intensities 
under a Lipschitz spectral-radius condition.

Torrisi~\cite{Torrisi2016} and Coutin et
al.~\cite{CoutinMassatReveillac2026} gave quantitative Gaussian
approximations for point-process functionals, with applications to
Hawkes processes. Massat~\cite[Theorem~3.1]{Massat2026} proved a
quantitative FCLT for a univariate nonlinear compound marked Hawkes
process started with an empty history. The compound count is centered
by its compensator, and the kernel has a finite first absolute moment.
Section~\ref{sec:limits} distinguishes compensator centering from the
two deterministic centerings for the counts.

Costa et al.~\cite{CostaEtAl2020} developed renewal methods for Hawkes
processes with signed, bounded-support kernels, and Cattiaux et
al.~\cite{CattiauxEtAl2022} used them to derive limit theorems.
Graham~\cite{Graham2021} established regenerative properties for
linear Hawkes processes with unbounded memory. Sulem et
al.~\cite{SulemEtAl2024} obtained cycle moment estimates for classes
of multivariate nonlinear models with compactly supported kernels.
Chen et al.~\cite{ChenEtAl2019} used Poisson coupling to control
dependence in a nonlinear multivariate model. Davis and
Kresin~\cite{DavisKresin2026} studied compensator-based inference
for compact-memory nonlinear models with signed kernels.
For sums of Erlang kernels, Duarte et al.~\cite{DuarteEtAl2019}
developed a finite-dimensional Markov representation and derived
stability and convergence to equilibrium under their assumptions.
The Markov representation allows one to use ergodic limit theory
for additive functionals under suitable recurrence and moment
conditions.

\paragraph{Contributions.}
We establish a joint count FCLT for multivariate nonlinear Hawkes
processes under the Lipschitz spectral-radius condition used for
stability. The result covers signed, integrable kernels and both
stationary and empty-history initialization. The main difficulty
is to control the effect of an innovation block assuming only
absolute integrability of the kernels and allowing for nonmonotone
intensity functions.
We apply a matrix resolvent to the conditional mean count discrepancy
and use a common linear envelope to obtain summable \(L^2\)
martingale projections. The same bounds control the centered
difference between the two initializations. The remaining
deterministic bias is governed by an integrated kernel tail. The
tail condition is also necessary when the kernels are nonnegative
and the intensity functions have positive baseline rates and a
uniform positive lower slope. This extends the scalar linear
zero-drift criterion of Horst and Xu to that multivariate nonlinear
class. A separate resampling argument gives positive definiteness
of the limiting covariance when all the intensity functions are
bounded away from zero.

\paragraph{Organization}
Section~\ref{sec:results} introduces the model and coupling,
states the limits for the three choices of centering, and gives
two bivariate examples. Section~\ref{sec:conclusion} summarizes the
results and the main proof ideas. Section~\ref{sec:proofs} presents
the proofs.

\paragraph{Notation}
For deterministic vectors, \(|x|\) denotes componentwise absolute
value and inequalities are componentwise. For a real number \(x\),
write \(x_+=\max(x,0)\). We use \(\lVert\cdot\rVert\)
for the Euclidean norm of a vector or the Frobenius norm of a matrix,
and \(\lVert U\rVert_{L^2}=(\E\lVert U\rVert^2)^{1/2}\).
For random vectors \(U,V\) we set
\(\Cov(U,V)=\E[(U-\E U)(V-\E V)^\top]\) and
\(\Var(U)=\Cov(U,U)\). For compatible matrix- or vector-valued
functions on \(\R_+=[0,\infty)\), convolution is
\[
  (F*H)(t)=\int_0^t F(t-s)H(s)\,\mathrm ds .
\]
The notation \(\Rightarrow\) denotes convergence in distribution.
We equip \(D([0,1],\R^d)\) with the Skorokhod \(J_1\) topology.

\section{Main results}
\label{sec:results}

\subsection{Model and Poisson coupling}
\label{sec:model}

Fix a finite dimension \(d\). For \(1\le i,j\le d\), let
\(h_{ij}:(0,\infty)\to\R\) be measurable and integrable in absolute
value. Let \(\nu_i\in\R\) and let the intensity function
\(\phi_i:\R\to[0,\infty)\) be \(L_i\)-Lipschitz. Write
\(a_i=\phi_i(\nu_i)\). The multivariate nonlinear Hawkes process is a multivariate counting measure
\(N=(N_1,\ldots,N_d)^\top\) that has conditional rates
\begin{equation}
  \lambda_i(t)=\phi_i\left(
      \nu_i+\sum_{j=1}^d\int_{(-\infty,t)}h_{ij}(t-s)\,N_j(\mathrm ds)
      \right),\qquad 1\le i\le d.
  \label{eq:model}
\end{equation}
Let \(G_{ij}(s)=L_i|h_{ij}(s)|\), \(A=\int_0^\infty G(s)\,\mathrm ds\),
and assume
\begin{equation}
  \rho(A)<1 .
  \label{eq:subcritical}
\end{equation}
Under assumption \eqref{eq:subcritical}, the multivariate nonlinear Hawkes process
has a unique stationary version \cite{BremaudMassoulie1996}.
Throughout, \(\pi\) denotes stationary initialization and
\(\varnothing\) denotes the recursion with \(N_i^\varnothing((-\infty,0])=0\)
for every \(i\). For either initialization \(\star\), let
\(N^\star(t)=N^\star((0,t])\) for \(t\ge0\), and let
\(\mu=\E N^\pi(1)\) denote the stationary mean rate vector.

Use independent unit-intensity Poisson random measures
\((\Pi_i)_{1\le i\le d}\) on \(\R\times(0,\infty)\) to construct the
processes by thinning:
\begin{equation}
  N_i(\mathrm dt)=\int_{(0,\infty)}
       \mathbf 1_{\{z\le\lambda_i(t)\}}\,\Pi_i(\mathrm dt,\mathrm dz).
  \label{eq:thinning}
\end{equation}
For Borel versions of the kernels, the strict-past integrals in
\eqref{eq:model} are predictable where the absolute integrals are
finite. To see this, enumerate the atoms after each deterministic
left endpoint by stopping times \(S\). The contribution
\(\mathbf 1_{\{S<t\}}h_{ij}(t-S)\) is predictable because the process
\((t-S)_+\) is continuous and adapted, and
\(\mathbf 1_{\{S<t\}}\) is left-continuous and adapted. Extend each
kernel to be zero at zero. Taking successively earlier left endpoints
gives predictable absolute integrals and, on the predictable set where
they are finite, the signed integrals. On its complement we set the
intensity equal to \(a_i\). Under the envelope constructed below this
exceptional set has zero \(\mathrm dt\,\mathrm d\mathbb P\) measure.
By compensation it contains no accepted Poisson atoms almost surely
on bounded intervals. Two processes using the same
future \(\Pi_i\) can disagree only at atoms in the strip between their
two thresholds. The total variation counting measure
\(\left|N_i-N'_i\right|\) thus has compensator density
\(\left|\lambda_i(t)-\lambda'_i(t)\right|\) on the interval of shared
innovations, with respect to the filtration containing both pasts.
This identity also applies after conditioning on any initial
histories independent of the shared future innovations.

The matrix convolution series
\begin{equation}
  \Psi=\sum_{r\ge1}G^{*r},\qquad
  \int_0^\infty\Psi(u)\,\mathrm du
       =\sum_{r\ge1}A^r=(I-A)^{-1}-I
  \label{eq:resolvent}
\end{equation}
is entrywise integrable. Integrating a convolution over all
nonnegative lags gives the product of the two kernel integrals,
using matrix multiplication. Thus \(G^{*r}\) integrates to \(A^r\).
Since the entries of \(G^{*r}\) are nonnegative, Tonelli's theorem
allows us to interchange the integral and the sum over \(r\).
The resulting matrix geometric series converges by
\eqref{eq:subcritical}.

A stationary linear process driven by the same Poisson innovations
provides a common bound on the counts under either initialization.

\begin{proposition}
\label{prop:construction}
Under \eqref{eq:subcritical} there is a stationary ergodic solution,
unique in law among stationary solutions with finite mean rates.
The stationary and empty-history solutions can be constructed
causally with the same innovations. Both are dominated coordinatewise
as counting measures by a stationary linear Hawkes process
\(\widehat N\) with baseline \(a\) and kernel \(G\). In particular,
\begin{equation}
   \sup_{k\in\Z}\E\left[
     \left(\sum_{i=1}^d\widehat N_i((k,k+1])\right)^2\right]<\infty .
   \label{eq:local-moment}
\end{equation}
\end{proposition}

\subsubsection{Coupling and summable projections}

For \(k\in\Z\), let \(I_k=(k,k+1]\), let
\(\F_k=\sigma(\Pi_i|_{(-\infty,k+1]\times(0,\infty)}:1\le i\le d)\),
and write
\[
  Y_k^\star=N^\star(I_k),\qquad
  P_jU=\E[U\mid\F_j]-\E[U\mid\F_{j-1}],
  \qquad \star\in\{\pi,\varnothing\}.
\]
Each \(Y_k^\star\) is \(\F_k\)-measurable. The tail
\(\bigcap_{k\in\Z}\F_k\) is trivial by independence of the
Poisson blocks.

The resolvent measures how a discrepancy in the past affects future
rates. This yields a summable bound on the effect of resampling one
Poisson block.

\begin{lemma}
\label{lem:projections}
Suppose two solutions are coupled through common innovations after
time \(r\), with both pasts included in the initial sigma field
\(\mathcal G_r\). Let \(\Delta\) be the vector of total variation
counting measures of their differences and set
\[
  f(t)=\E\left[|\lambda(t)-\lambda'(t)|\mid\mathcal G_r\right],
  \qquad
  g(t)=\int_{(-\infty,r]}G(t-s)\,\Delta(\mathrm ds),
  \qquad t>r .
\]
If the rates and \(g\) are conditionally integrable on each bounded
interval after \(r\), then, with \(g\) extended by zero on
\((-\infty,r]\),
\begin{equation}
  f(t)\le g(t)+\int_r^t\Psi(t-s)g(s)\,\mathrm ds
  \quad\text{for almost every }t>r .
  \label{eq:response}
\end{equation}
For either initialization there is a single nonnegative summable
sequence \((b_\ell)_{\ell\ge0}\), independent of \(j\), such that
\begin{equation}
  \lVert P_jY_{j+\ell}^\star\rVert_{L^2}\le b_\ell ,
  \qquad j\in\Z,\quad \ell\ge0.
  \label{eq:projection-bound}
\end{equation}
\end{lemma}

\subsection{Functional limits and centering}
\label{sec:limits}

\subsubsection{Centering by the actual mean}

We first center the counts by their expected values under the chosen
initialization. The limiting covariance is determined by the stationary
block counts in both cases.

\begin{theorem}
\label{thm:fclt}
Under \eqref{eq:subcritical}, for either initialization
\(\star\in\{\pi,\varnothing\}\),
\begin{equation}
  \left(\frac{N^\star(Tt)-\E N^\star(Tt)}{\sqrt T}\right)_{0\le t\le1}
      \Rightarrow \left(\Sigma^{1/2}B(t)\right)_{0\le t\le1},
  \qquad T\to\infty ,
  \label{eq:fclt}
\end{equation}
in \(D([0,1],\R^d)\), where \(B\) is a standard \(d\)-dimensional
Brownian motion and
\begin{equation}
  \Sigma=\sum_{k\in\Z}\Cov(Y_0^\pi,Y_k^\pi).
  \label{eq:covariance}
\end{equation}
The covariance series converges absolutely and \(\Sigma\) is
symmetric and nonnegative definite. In stationarity
\(\E N^\pi(Tt)=Tt\mu\).
\end{theorem}

Taking \(\phi_i(x)=x_+\), \(\nu_i\ge0\), and \(h_{ij}\ge0\) in
\eqref{eq:model} gives the linear Hawkes model. With an empty
history, Theorem~\ref{thm:fclt} recovers the FCLT centered by the
actual mean in Bacry et al.~\cite[Theorem~2]{BacryEtAl2013}.
Their covariance formula gives
\[
\Sigma=(I-A)^{-1}\diag(\mu)(I-A)^{-\top},
\]
where
\(A=\int_0^\infty h(s)\,\mathrm ds\) and \(\mu=(I-A)^{-1}\nu\).

A positive lower bound on every intensity function ensures that every
nonzero linear combination of the component counts has positive limiting
variance.

\begin{proposition}
\label{prop:positive-covariance}
If \(\inf_{x\in\R}\phi_i(x)>0\) for every \(i\), then the covariance
\(\Sigma\) in Theorem~\ref{thm:fclt} is positive definite.
\end{proposition}

\subsubsection{Centering by the compensator}

Centering by the compensator gives counting martingales with a diagonal
limiting covariance.

\begin{proposition}
\label{prop:compensator}
Under \eqref{eq:subcritical}, for either initialization let
\(M_i^\star(t)=N_i^\star(t)-\int_0^t\lambda_i^\star(s)\,\mathrm ds\).
Then in \(D([0,1],\R^d)\),
\begin{equation}
\label{eq:compensator-fclt}
 \big(T^{-1/2}M^\star(Tt)\big)_{0\le t\le1}
 \Rightarrow \big(\diag(\mu)^{1/2}B(t)\big)_{0\le t\le1}.
\end{equation}
\end{proposition}

Centering by the deterministic mean keeps the integrated-intensity
fluctuations in the centered count and gives the covariance in
\eqref{eq:covariance}.

\subsubsection{Stationary-mean centering from an empty history}

For the stationary process, the actual mean count is \(T\mu\).
For a process started with an empty history, using \(T\mu\) in
place of its actual mean introduces the deterministic discrepancy
\(b(T)\) below. Bacry et al.~\cite[Corollary~1]{BacryEtAl2013}
justify this replacement for linear multivariate Hawkes processes
under a kernel half-moment condition.
For \(T\ge0\), let \(Q_T\) be the integrated kernel tail matrix
and \(q(T)\) the sum of its entries.
\[
  Q_T=\int_0^\infty (u\wedge T)G(u)\,\mathrm du,\qquad
  q(T)=\sum_{i,j=1}^d(Q_T)_{ij},
  \qquad
  b(T)=T\mu-\E N^\varnothing(T).
\]

The next result bounds the centering error by \(Q_T\) and identifies
when the tail condition is also necessary.

\begin{theorem}
\label{thm:bias}
Under \eqref{eq:subcritical}, the componentwise bound
\begin{equation}
  \sup_{0\le s\le T}|b(s)|\le (I-A)^{-1}Q_T\mu
  \label{eq:bias-upper}
\end{equation}
holds for every \(T\ge0\). In particular, \(q(T)=o(\sqrt T)\)
suffices for
\begin{equation}
  \left(\frac{N^\varnothing(Tt)-Tt\mu}{\sqrt T}\right)_{0\le t\le1}
       \Rightarrow \left(\Sigma^{1/2}B(t)\right)_{0\le t\le1}.
  \label{eq:stationary-centering}
\end{equation}
The condition \(q(T)=o(\sqrt T)\) holds if
\(\int_0^\infty\sqrt u\,G_{ij}(u)\,\mathrm du<\infty\) for all \(i,j\).

Suppose additionally that the kernels are nonnegative,
\(\phi_i(\nu_i)>0\), and each intensity function \(\phi_i\)
satisfies the following inequality for some \(\ell_i>0\)
\begin{equation}
  \phi_i(\nu_i+y)-\phi_i(\nu_i+x)\ge\ell_i(y-x),
  \qquad 0\le x\le y .
  \label{eq:lower-slope}
\end{equation}
Then \eqref{eq:stationary-centering} holds if and only if
\(q(T)=o(\sqrt T)\).
\end{theorem}

For instance, \(\phi_i(\nu_i+x)=a_i+\ell_i x_+
 +\eta_i(1-e^{-x_+})\) with \(a_i,\ell_i,\eta_i>0\) satisfies
\eqref{eq:lower-slope} and has Lipschitz constant \(\ell_i+\eta_i\).

The condition in Theorem~\ref{thm:bias} is strictly weaker than the
half-moment condition. Following the univariate linear example of
Horst and Xu~\cite[after Theorem~2.9]{HorstXu2026}, take an entry
\(G_{ij}(u)\) proportional to \((1+u)^{-3/2}(2+\log(1+u))^{-1}\),
and choose the proportionality constant to satisfy
\eqref{eq:subcritical}. For this entry,
\(\int_0^\infty\sqrt u\,G_{ij}(u)\,\mathrm du=\infty\), whereas
\(\int_0^\infty(u\wedge T)G_{ij}(u)\,\mathrm du
=O(\sqrt T/\log T)\) as \(T\to\infty\).
To relate the criteria, for a nonnegative kernel \(g\) set
\(H(T)=\int_0^T u g(u)\,\mathrm du\). Then
\[
 T\int_T^\infty g(u)\,\mathrm du
 \le \sum_{k\ge0}2^{-k}H(2^{k+1}T).
\]
If \(H(T)=o(\sqrt T)\), division by \(\sqrt T\) bounds the
right side by a constant times
\(\sup_{r\ge T}H(r)/\sqrt r\), which tends to zero.
The converse follows because \(H(T)\le\int_0^\infty(u\wedge T)g(u)\,\mathrm du\).
Thus the criteria agree for the nonnegative scalar kernel in
Horst and Xu's model.

\subsection{Bivariate examples}
\label{sec:examples}

\subsubsection{A bounded nonlinear intensity and a power-law kernel}

Consider a bivariate process in which \(N_1\) is Poisson with
rate \(r>0\). Let
\[
   \lambda_2(t)=\nu+a\left(1-e^{-S_t}\right),\qquad
   S_t=\int_{(-\infty,t)}h(t-s)\,N_1(\mathrm ds),\qquad
   h(u)=c(1+u)^{-1-\beta},
\]
where \(\nu,a,c>0\) and \(0<\beta<1\). Under empty-history
initialization the shot-noise integral is restricted to \((0,t)\).
As the input \(S_t\) increases, the rate \(\lambda_2(t)\)
approaches the upper bound \(\nu+a\).
This is a special case of \eqref{eq:model} with
\(\phi_2(x)=\nu+a(1-e^{-x_+})\) on \(\R\) and only the entry
\(h_{21}=h\) nonzero. The influence matrix has spectral radius
zero. Set
\[
  f(u)=1-e^{-h(u)},\qquad
  F=\int_0^\infty f(u)\,\mathrm du,\qquad
  L=e^{-rF},\qquad
  K_\beta=\frac{ar c L}{\beta(1-\beta)} .
\]

The following corollary computes the bias and covariance and shows how
the stationary-mean centered limit changes at \(\beta=1/2\).

\begin{corollary}
\label{cor:power}
In this model \(\mu_1=r\), \(\mu_2=\nu+a(1-L)\), and
\(b_1(T)=0\). The second component of the bias satisfies
\begin{equation}
  b_2(T)\sim K_\beta T^{1-\beta}.
  \label{eq:power-bias}
\end{equation}
Writing \(e_2=(0,1)^\top\), at \(\beta=1/2\) the limit under
stationary centering is
\begin{equation}
  \left(\frac{N^\varnothing(Tt)-Tt\mu}{\sqrt T}\right)_{0\le t\le1}
    \Rightarrow
  \left(\Sigma^{1/2}B(t)-K_{1/2}\sqrt t\,e_2\right)_{0\le t\le1}.
  \label{eq:critical-drift}
\end{equation}
For \(\beta>1/2\), the limit is \eqref{eq:stationary-centering}.
For \(\beta<1/2\), the second component at \(t=1\) under stationary
centering tends to \(-\infty\) in probability. For each \(\beta\),
the covariance in Theorem~\ref{thm:fclt} has entries
\begin{equation}
\begin{aligned}
  \Sigma_{11} &= r,\qquad
  \Sigma_{12}=\Sigma_{21}=arLF,\\
  \Sigma_{22} &= \mu_2+
       2a^2L^2\int_0^\infty
       \left(\exp\left\{r\int_0^\infty f(u)f(u+s)\,\mathrm du\right\}
              -1\right)\mathrm ds .
\end{aligned}
  \label{eq:explicit-covariance}
\end{equation}
This covariance is positive definite.
\end{corollary}

\subsubsection{Bidirectional excitation and inhibition}
\label{sec:feedback-example}

Let \(U_i(t)=\int_{(-\infty,t)}e^{-(t-s)}N_i(\mathrm ds)\) and take
\[
 \lambda_1(t)=1+0.85\tanh(U_2(t)),\qquad
 \lambda_2(t)=1.1-0.35\tanh(U_1(t)).
\]
Here \(h_{12}(u)=e^{-u}\), \(h_{21}(u)=-e^{-u}\), and the diagonal
kernels are zero. Type 2 excites type 1, which in turn inhibits
type 2. The Lipschitz matrix has spectral radius
\(\sqrt{0.85\cdot0.35}\simeq0.545\). The intensity functions
are bounded below by \(0.15\) and \(0.75\), respectively, so
Proposition~\ref{prop:positive-covariance} applies. The exponential
kernel also has a finite first absolute moment, so centering by
the stationary mean applies from an empty history.

The state decays exponentially between events and has a unit
jump in the observed component at each event. We simulate both
models below by thinning candidate events with these exact state
updates. We first check the simulation against the affine model
with the same exponential decay and \(\lambda_1=1+0.85 U_2\),
\(\lambda_2=1.1+0.35 U_1\). In the affine model both rates decay
between events, so their current values bound them until the next
candidate event. With \(\nu=(1,1.1)^\top\),
\(A_{12}=0.85,\ A_{21}=0.35,\ A_{ii}=0\), the exact covariance
\((I-A)^{-1}\diag((I-A)^{-1}\nu)(I-A)^{-\top}\) has entries
\((8.603,5.509,4.866)\) in the order \(11,12,22\).
The batch means estimates are \((8.557,5.435,4.840)\), with
Monte Carlo standard errors \((0.275,0.167,0.119)\). All three
estimates are within \(0.5\) standard errors of
their benchmarks.

In the signed model the reachable upper rates are \(1.85\)
and \(1.1\). For the first two columns of Table~\ref{tab:simulated-cov},
we simulate 6,000 independent runs at each window length from zero,
with a warm-up of 50 time units. Each column reports the sample
covariance of the window counts divided by the window length.
The last column gives a long-run approximation from one path,
using \(3{,}200\) nonoverlapping batches of length \(800\)
after a warm-up of \(500\). For counts \(C_1,\ldots,C_K\) in
batches of length \(b\), we use
\[
 \widehat\Sigma_b
 =\frac{1}{b(K-1)}\sum_{k=1}^K(C_k-\overline C)(C_k-\overline C)^\top .
\]
The affine check uses the same batch design. The batch means
standard errors are estimated from 40 groups of 80 consecutive
batch cross-products. They describe simulation variation at the
chosen batch length. The finite windows give different estimates
of the \(11\) entry, while both windows and the longer batches
give positive estimates of the \(12\) entry. In particular, the
batch means estimate of \(\Sigma_{12}\) is \(0.174\),
with standard error \(0.022\). These results provide
numerical evidence for a positive long-run cross-covariance in
this signed-feedback example. 

\begin{table}[!htbp]
\centering
\caption{Estimates of count covariance divided by the window or batch length
in the signed-feedback model. Monte Carlo standard errors are in parentheses.}
\label{tab:simulated-cov}
\begin{tabular}{lccc}
\hline
Entry & Window \(T=100\) & Window \(T=400\) & Batch means \\
\hline
\(11\) & \(1.463\;(0.026)\) & \(1.525\;(0.027)\) & \(1.494\;(0.037)\) \\
\(12\) & \(0.178\;(0.014)\) & \(0.209\;(0.015)\) & \(0.174\;(0.022)\) \\
\(22\) & \(0.750\;(0.014)\) & \(0.797\;(0.015)\) & \(0.777\;(0.020)\) \\
\hline
\end{tabular}
\end{table}

\begin{samepage}
\section{Conclusion}
\label{sec:conclusion}

In this paper, we establish a functional central limit theorem
for multivariate nonlinear Hawkes processes.
The same joint Brownian limit holds in stationarity and from an
empty history when each process is centered by its own mean.
The main technical point is to turn a conditional coupling bound
into summable martingale projections under integrable signed
kernels. This also controls the centered effect of the initial
history. The integrated kernel tail then determines when the
empty-history mean can be replaced by the stationary mean,
with a sharp criterion in the positive lower-slope class.
A uniform positive lower bound on the intensity functions ensures
a nondegenerate limiting covariance. The two examples illustrate
critical centering drift and covariance under bidirectional
excitation and inhibition.

\end{samepage}

\section{Proofs}
\label{sec:proofs}

\subsection*{Proof of Proposition~\ref{prop:construction}}

\paragraph{Step 1. Linear envelope.}
Start with \(\widehat N^{(0)}=0\) and let
\[
 \widehat\lambda_i^{(r+1)}(t)=a_i+
    \sum_j\int_{(-\infty,t)}G_{ij}(t-s)\,\widehat N_j^{(r)}(\mathrm ds),
 \qquad
 \widehat N_i^{(r+1)}(\mathrm dt)=
    \int\mathbf 1_{\{z\le\widehat\lambda_i^{(r+1)}(t)\}}\,
       \Pi_i(\mathrm dt,\mathrm dz).
\]
Each iterate is stationary. If \(\widehat\mu^{(r)}\) is its mean rate
vector, compensation gives
\[
 \widehat\mu^{(r+1)}=a+A\widehat\mu^{(r)}
   =\sum_{k=0}^{r} A^k a\le (I-A)^{-1}a .
\]
Nonnegativity of \(G\) makes both the rates and counting measures
nondecreasing in \(r\). For every bounded interval \(J\),
\[
\E\widehat N_i(J)\le |J|[(I-A)^{-1}a]_i,
\]
by monotone convergence, so the limit is locally finite.
The same theorem applied to the nonnegative kernel integrals yields
\[
 \lim_{r\to\infty}\widehat\lambda_i^{(r+1)}(t)
  = a_i+\sum_j\int_{(-\infty,t)}G_{ij}(t-s)\,
                      \widehat N_j(\mathrm ds)
  =:\widehat\lambda_i(t).
\]
Let \(\widetilde N_i\) be the thinning of \(\Pi_i\) at
\(\widehat\lambda_i\). For a bounded interval \(J\), the strip
identity and the formula for the mean rates give
\begin{align*}
 \E|\widetilde N_i-\widehat N_i^{(r+1)}|(J)
 &=\int_J\E\big[\widehat\lambda_i(t)-
                 \widehat\lambda_i^{(r+1)}(t)\big]\,\mathrm dt\\
 &=|J|\left[\sum_{k=r+1}^{\infty}A^k a\right]_i
 \longrightarrow0.
\end{align*}
Also, \(\widehat N_i^{(r+1)}\uparrow\widehat N_i\) and
\(\E\widehat N_i(J)<\infty\), so
\(\E|\widehat N_i-\widehat N_i^{(r+1)}|(J)\to0\).
The triangle inequality gives
\(\E|\widehat N_i-\widetilde N_i|(J)=0\). Taking a countable
cover by bounded intervals identifies the limit with the linear
thinning equation almost surely.

\paragraph{Step 2. Nonlinear construction.}
For the nonlinear process iterate \eqref{eq:model} and
\eqref{eq:thinning} from zero. For the empty-history version perform
the updates only at positive times. Every iterate is dominated by
\(\widehat N\), since
\[
  \phi_i\left(\nu_i+\sum_j\int_{(-\infty,t)} h_{ij}(t-s)\,
                      N_j^{(r)}(\mathrm ds)\right)
  \le a_i+\sum_j\int_{(-\infty,t)}G_{ij}(t-s)\,
                      \widehat N_j(\mathrm ds).
\]
Let \(\lambda^{(r)}\) be the rate generating the \(r\)th iterate,
and set \(\lambda^{(0)}=0\). Write
\(d^{(r)}(t)=\E|\lambda^{(r)}(t)-\lambda^{(r-1)}(t)|\).
For each initialization \(d^{(1)}(t)\le a\), since the first rate is
\(a\) on the active time interval. For \(r\ge1\), the Lipschitz bound
and the strip compensator give, on the active time interval,
\begin{align*}
 d_i^{(r+1)}(t)
 &\le \sum_j\E\int_{(-\infty,t)}G_{ij}(t-s)\,
            |N_j^{(r)}-N_j^{(r-1)}|(\mathrm ds)\\
 &=\sum_j\int_{-\infty}^t G_{ij}(t-s)d_j^{(r)}(s)\,\mathrm ds .
\end{align*}
For the empty history, \(d^{(r)}(s)=0\) when \(s\le0\). Thus, if
\(d^{(r)}(s)\le A^{r-1}a\) for almost every \(s\), then
\[
 d^{(r+1)}(t)\le\int_0^\infty G(v)A^{r-1}a\,\mathrm dv=A^r a
\]
for almost every \(t\). Induction gives \(d^{(r)}(t)\le A^{r-1}a\)
for all \(r\ge1\) and almost every \(t\).
For a bounded interval \(J\) the strip identity therefore yields
\[
 \E\sum_{r\ge1}|N_i^{(r)}-N_i^{(r-1)}|(J)
  =\int_J\sum_{r\ge1}\E|\lambda_i^{(r)}(t)-\lambda_i^{(r-1)}(t)|\,\mathrm dt
  \le |J|[(I-A)^{-1}a]_i .
\] The same sum is finite almost surely, so the measures
eventually agree on each bounded interval and have a locally
finite causal limit.

Write \(N\) for the limiting counts and set
\(H_i(t)=\sum_j\int_{(-\infty,t)}|h_{ij}(t-s)|\,\widehat N_j(\mathrm ds)\).
With \(\widehat\mu=(I-A)^{-1}a\), stationarity of the envelope
and Tonelli's theorem give, for every bounded interval \(J\),
\[
 \E\int_J H_i(t)\,\mathrm dt
   =|J|\sum_j\widehat\mu_j\int_0^\infty|h_{ij}(u)|\,\mathrm du<\infty.
\]
For \(\mathrm dt\,\mathrm d\mathbb P\)-almost every \((t,\omega)\),
we have
\[
 \sum_j\int_{(-\infty,t)}h_{ij}(t-s)N_j^{(r)}(\mathrm ds)
 \longrightarrow
 \sum_j\int_{(-\infty,t)}h_{ij}(t-s)N_j(\mathrm ds).
\]
Indeed, the integrals agree eventually on each bounded portion of
the past, and the absolute contribution of the omitted past in
either integral is bounded by the corresponding tail of \(H_i(t)\).
Let \(\lambda_i(t)\) be the rate computed from \(N\).
On the active times, Lipschitz continuity gives
\(\lambda_i^{(r+1)}(t)\to\lambda_i(t)\), with
\(|\lambda_i^{(r+1)}(t)-\lambda_i(t)|\le 2L_iH_i(t)\).
For the empty history the rates are set to zero on \(t\le0\).
If \(N_i^\lambda\) is the thinning at \(\lambda_i\), dominated
convergence and the strip identity now give
\[
 \E|N_i^\lambda-N_i^{(r+1)}|(J)
   =\E\int_J|\lambda_i(t)-\lambda_i^{(r+1)}(t)|\,\mathrm dt
   \longrightarrow0 .
\]
On the other hand, for the same \(J\),
\[
 \E|N_i-N_i^{(r+1)}|(J)
 \le \sum_{m\ge r+2}\E|N_i^{(m)}-N_i^{(m-1)}|(J)\longrightarrow0
\]
by summability of the successive discrepancies. The triangle
inequality gives, for each bounded interval \(J\),
\[
 \E|N_i-N_i^\lambda|(J)
 \le \E|N_i-N_i^{(r+1)}|(J)+\E|N_i^{(r+1)}-N_i^\lambda|(J)
 \longrightarrow 0 .
\]
Taking \(J=(-m,m]\) for all integers \(m\ge1\) gives \(N_i=N_i^\lambda\)
as counting measures almost surely.

For the stationary initialization, let \(\mathcal S_r(\Pi)=N^{(r)}\)
and \(\mathcal S(\Pi)=N\). Define the time shift by
\((\tau_v N)_i(J)=N_i(J+v)\) and
\((\tau_v\Pi)_i(J\times C)=\Pi_i((J+v)\times C)\).
Starting with \(\mathcal S_0=0\), suppose
\(\mathcal S_r(\tau_v\Pi)=\tau_v\mathcal S_r(\Pi)\). Substitution of
\(u=s+v\) in the rate integral gives
\begin{align*}
 \lambda_i^{(r+1)}(t;\tau_v\Pi)
 &= \phi_i\left(\nu_i+\sum_j\int_{(-\infty,t+v)}
                h_{ij}(t+v-u)N_j^{(r)}(\mathrm du)\right)\\
 &= \lambda_i^{(r+1)}(t+v;\Pi).
\end{align*}
Equation~\eqref{eq:thinning} then gives
\(\mathcal S_{r+1}(\tau_v\Pi)=\tau_v\mathcal S_{r+1}(\Pi)\).
Passing to the limit, for each fixed \(v\in\R\) we obtain
\[
 \tau_vN=\mathcal S(\tau_v\Pi)\quad\text{almost surely},\qquad
 \mathcal L(\tau_vN)=\mathcal L(\mathcal S(\Pi))=\mathcal L(N),
\]
where the equality of laws uses translation invariance of the
Poisson law. This proves stationarity. For an event \(B\) invariant
under \(\tau_1\), the equivariance gives
\[
 \mathbf 1_{\{\Pi\in\mathcal S^{-1}(B)\}}
 =\mathbf 1_{\{N\in B\}}
 =\mathbf 1_{\{\tau_1 N\in B\}}
 =\mathbf 1_{\{\tau_1\Pi\in\mathcal S^{-1}(B)\}}
 \quad\text{almost surely}.
\]
The unit shift acts on the independent, identically distributed Poisson
blocks \(I_k=(k,k+1]\), so its invariant events have probability
zero or one. Hence \(\mathbb P(N\in B)\in\{0,1\}\), which proves
ergodicity. Uniqueness in the finite-mean stationary class follows
from Br\'emaud and Massouli\'e~\cite[Theorem~7]{BremaudMassoulie1996}.

\paragraph{Step 3. Local second moments.}
For the moment bound use the multitype Poisson cluster
representation of the stationary linear process
\cite{HawkesOakes1974,JovanovicEtAl2015}. An event of type \(j\)
has independent Poisson numbers of type \(i\) children with
means \(A_{ij}\). Let \(W_j^{(r)}\) be the progeny of a type-\(j\)
immigrant through generation \(r\), including the immigrant, and
write \(m_j^{(r)}=\E W_j^{(r)}\), \(q_j^{(r)}=\E[(W_j^{(r)})^2]\).
If \(K_{ij}\) denotes the number of children of type \(i\), the
branching property gives
\[
 W_j^{(r+1)}=1+\sum_i\sum_{\ell=1}^{K_{ij}}W_{i,\ell}^{(r)},
\]
where the copies \(W_{i,\ell}^{(r)}\) are independent of one another
and of the offspring counts. The \(i\)th compound Poisson sum has
mean \(A_{ij}m_i^{(r)}\) and variance \(A_{ij}q_i^{(r)}\).
Summing over \(i\) gives
\[
  m^{(r+1)}=\mathbf 1+A^\top m^{(r)},\qquad
  q_j^{(r+1)}=
       \left(m_j^{(r+1)}\right)^2+(A^\top q^{(r)})_j .
\]
Starting from \(m^{(0)}=q^{(0)}=\mathbf 1\), set
\(m_*=(I-A^\top)^{-1}\mathbf 1\). Then \(m^{(r)}\le m_*\), and
\[
  q^{(r)}\le (A^\top)^r\mathbf 1+
     \sum_{k=0}^{r-1}(A^\top)^k (m_{*,j}^2)_{j=1}^d .
\]
Both bounds are finite uniformly in \(r\) because \(\rho(A)<1\).
Monotone convergence gives \(\E W_j^2<\infty\) for the full
cluster size \(W_j=\lim_r W_j^{(r)}\).
For a realized type-\(j\) cluster with event lags
\(\tau_1,\ldots,\tau_{W_j}\), its translate rooted at \(s\) contributes
\(C_{j,s}(J)=\sum_{\ell=1}^{W_j}\mathbf 1_J(s+\tau_\ell)\) points
to \(J\). Thus
\[
 \int_\R C_{j,s}(J)\,\mathrm ds=|J|W_j,\qquad
 \int_\R C_{j,s}(J)^2\,\mathrm ds
 =\sum_{\ell,k=1}^{W_j}|(J-\tau_\ell)\cap(J-\tau_k)|
 \le |J|W_j^2 .
\]
Let \(C(J)=\sum_i\widehat N_i(J)\).
Applying the mean and variance formulas to the independent
Poisson immigrant processes with rates \(a_j\) yields
\begin{align*}
 \E C(J)&=|J|\sum_j a_j\E W_j ,\\
 \Var(C(J))&=\sum_j a_j\int_\R\E[C_{j,s}(J)^2]\,\mathrm ds
              \le |J|\sum_j a_j\E W_j^2 .
\end{align*}
For \(|J|=1\), adding the variance and squared mean gives a bound
independent of the location of \(J\), which proves \eqref{eq:local-moment}.

\subsection*{Proof of Lemma~\ref{lem:projections}}

\paragraph{Step 1. Resolvent estimate.}
The Lipschitz and conditional strip bounds give, componentwise,
\begin{align*}
 f_i(t)
 &\le g_i(t)+\sum_j\int_{(r,t)}
    G_{ij}(t-s)\,\E[\Delta_j(\mathrm ds)\mid\mathcal G_r]\\
 &=g_i(t)+\sum_j\int_r^t G_{ij}(t-s)f_j(s)\,\mathrm ds .
\end{align*}
Extend \(f\) and \(g\) by zero through \(r\) in the convolution
integrals. Iterating \(m\) times gives
\[
 f(t)\le g(t)+\sum_{\ell=1}^{m-1}(G^{*\ell}*g)(t)
                  +(G^{*m}*f)(t).
\]
For every \(t_0>r\), Tonelli's theorem bounds the integral of
the last term by \(A^m\int_r^{t_0} f(s)\,\mathrm ds\), which tends
to zero componentwise.
By monotone convergence, the nonnegative partial sums increase to
\(g(t)+\int_r^t\Psi(t-s)g(s)\,\mathrm ds\). This limit is integrable
on bounded intervals by \eqref{eq:resolvent} and local integrability
of \(g\). Passing to a subsequence for which the residual tends to
zero almost everywhere proves the bound.

\paragraph{Step 2. Single-block projection bound.}
To estimate the effect of one time interval on later counts,
we replace the innovations on \(I_j\) by an independent copy
and use the original innovations outside \(I_j\). This is the
single-innovation coupling of Wu~\cite{Wu2005}. Denote the new
process by \(N'\) and its block counts by \(Y_k'\), suppressing
the initialization index. Each marginal process has the prescribed
law and satisfies the moment bound
\eqref{eq:local-moment}. The two pasts agree up to time \(j\).
Set \(r=j+1\) and let \(\mathcal G_r\) be generated by
\(\F_j\) and the replacement block. The past forcing in
\eqref{eq:response} is \(g(t)=\int_{I_j}G(t-s)\,\Delta(\mathrm ds)\)
for \(t>r\). It is locally integrable because \(G\) is integrable
and \(\Delta(I_j)\) is finite. By Tonelli's theorem and nonnegativity,
\begin{align*}
 f(t)&\le \int_{I_j}\left[G(t-s)+
             \int_r^t\Psi(t-v)G(v-s)\,\mathrm dv\right]\Delta(\mathrm ds)\\
 &\le \int_{I_j}(G+\Psi*G)(t-s)\,\Delta(\mathrm ds)
  = \int_{I_j}\Psi(t-s)\,\Delta(\mathrm ds) .
\end{align*}
For \(t\in I_{j+\ell}\), \(s\in I_j\), and \(\ell\ge1\), the lag
\(t-s\) lies in \([\ell-1,\ell+1]\). Combining the conditional strip
identity with the last bound gives
\begin{align*}
 \E[\lVert Y_{j+\ell}-Y'_{j+\ell}\rVert\mid\mathcal G_r]
 &\le \sum_i\int_{I_{j+\ell}}f_i(t)\,\mathrm dt\\
 &\le \sqrt d\,\lVert\Delta(I_j)\rVert
             \int_{\ell-1}^{\ell+1}\lVert\Psi(u)\rVert\,\mathrm du .
\end{align*}
Taking the conditional expectation given \(\F_j\) yields the
corresponding bound given the original block history.
The vector \(\Delta(I_j)\) is bounded componentwise by \(Y_j+Y'_j\),
so its \(L^2\) norm is uniformly bounded by \eqref{eq:local-moment}.
Conditional Jensen's inequality gives the same bound for
\(\E[\lVert\Delta(I_j)\rVert\mid\F_j]\). The replacement and
future blocks are independent of the original block given \(\F_{j-1}\).
Thus \(\E[Y'_{j+\ell}\mid\F_j]=\E[Y_{j+\ell}\mid\F_{j-1}]\), and
\[
 P_jY_{j+\ell}=\E[Y_{j+\ell}-Y'_{j+\ell}\mid\F_j].
\]
In particular, for \(\ell\ge1\),
\[
 \lVert P_jY_{j+\ell}\rVert_{L^2}
 \le \sqrt d\,\lVert\Delta(I_j)\rVert_{L^2}
            \int_{\ell-1}^{\ell+1}\lVert\Psi(u)\rVert\,\mathrm du
 \le C\int_{\ell-1}^{\ell+1}\lVert\Psi(u)\rVert\,\mathrm du
 =: b_\ell .
\]
For \(\ell=0\), \(\lVert P_jY_j\rVert_{L^2}\le\lVert Y_j\rVert_{L^2}\),
which is uniformly bounded by a constant \(b_0\) by
\eqref{eq:local-moment}. Since almost every \(u>0\) lies in at most
two of the integration intervals, \(\sum_{\ell\ge1}b_\ell
\le2C\int_0^\infty\lVert\Psi(u)\rVert\,\mathrm du<\infty\).

\subsection*{Proof of Theorem~\ref{thm:fclt}}

\paragraph{Step 1. A maximal bound for square-integrable blocks.}
We use the same maximal bound for the jumps of the martingale
and the counts in individual blocks. If \(U_k\), \(k\in\Z\), is a
stationary square-integrable sequence, then for every integer \(n\ge1\),
\[
  \frac1n\E\max_{0\le k<n}\lVert U_k\rVert^2
  \le \varepsilon^2+
     \E\left[\lVert U_0\rVert^2
          \mathbf 1_{\{\lVert U_0\rVert>\varepsilon\sqrt n\}}\right].
\]
This follows by bounding the maximum of the terms above
\(\varepsilon^2n\) by their sum. Let \(n\to\infty\) and then
\(\varepsilon\downarrow0\). The same conclusion holds for any
block of \(\mathcal O(n)\) consecutive indices by stationarity
and the same bound.

\paragraph{Step 2. Stationary martingale approximation.}
Write \(Y_k=Y_k^\pi\). The bound in Lemma~\ref{lem:projections}
allows us to sum the effects of the \(j\)th innovation block on
the counts in that block and all later blocks. This is Hannan's
projection condition \cite{VolnyWang2014}, and it gives the
\(L^2\)-convergent series
\(D_j=\sum_{\ell\ge0}P_jY_{j+\ell}\).
The sequence \(D_j\) consists of stationary ergodic martingale
differences with respect to \(\F_j\). The trivial remote past
and backward martingale convergence give
\(Y_k-\mu=\sum_{j\le k}P_jY_k\) in \(L^2\). Let
\(V_{j,\ell}=P_jY_{j+\ell}\) and \(M_m=\sum_{j=0}^{m-1}D_j\).
For every \(m\ge0\) the projection expansion gives
\begin{equation}
  N^\pi(m)-m\mu-M_m
   =\sum_{\ell\ge0}\left(
      \sum_{k=0}^{m-1} V_{k-\ell,\ell}
       -\sum_{k=0}^{m-1} V_{k,\ell}\right)
  \label{eq:martingale-approximation}
\end{equation}
in \(L^2\). For fixed \(\ell\ge1\), write the difference in parentheses as
\[
  B_{m,\ell}=\sum_{k=-\ell}^{-1}V_{k,\ell}
             -\sum_{k=m-\ell}^{m-1}V_{k,\ell}.
\]
Each sum contains \(\ell\) terms. For \(n\ge\ell\), the triangle
inequality and stationarity give
\begin{align*}
 \frac1n\E\max_{0\le m\le n}\lVert B_{m,\ell}\rVert^2
 &\le \frac{4\ell^2}{n}\E\max_{-\ell\le k<n}\lVert V_{k,\ell}\rVert^2\\
 &\le \frac{4\ell^2}{n}\E\max_{0\le k<2n}\lVert V_{k,\ell}\rVert^2
   \longrightarrow 0 .
\end{align*}
The limit follows from Step 1 because \((V_{k,\ell})_{k\in\Z}\) is
stationary and square-integrable. The term for \(\ell=0\) is zero.
For each \(\ell\), the two sums in
\eqref{eq:martingale-approximation} are martingales in \(m\)
with the filtrations shifted by \(\ell\) and \(0\), respectively.
For either shift \(s\in\{0,\ell\}\), Doob's inequality and
orthogonality give
\[
 \left\lVert\max_{0\le m\le n}
     \left\lVert\sum_{k=0}^{m-1}V_{k-s,\ell}\right\rVert
   \right\rVert_{L^2}
 \le 2\left(\sum_{k=0}^{n-1}\lVert V_{k-s,\ell}\rVert_{L^2}^2
       \right)^{1/2}
 \le 2\sqrt n\,b_\ell .
\]
Thus the normalized maximum of the terms with \(\ell>J\) in
\eqref{eq:martingale-approximation} has \(L^2\) norm at most
\(4\sum_{\ell>J}b_\ell\). Taking \(n\to\infty\) for fixed \(J\)
and then \(J\to\infty\) gives
\begin{equation}
  \frac1{\sqrt n}\max_{0\le m\le n}
     \left\lVert N^\pi(m)-m\mu-M_m\right\rVert
       \longrightarrow0
   \quad\text{in }L^2 .
  \label{eq:max-approximation}
\end{equation}

Orthogonality of the projections gives
\[
  \Cov(Y_0,Y_k)=
    \sum_{j\le\min(0,k)}\E\left[(P_jY_0)(P_jY_k)^\top\right].
\]
Cauchy--Schwarz inequality bounds the sum of the norms over \(k,j\) by
\((\sum_{\ell\ge0}b_\ell)^2\), using \(i=-j\) and \(\ell=k-j\).
With these indices, stationarity gives the identities
\[
 \Sigma=\sum_{i,\ell\ge0}\E[(P_0Y_i)(P_0Y_\ell)^\top]
       =\E[D_0D_0^\top],\qquad
 \frac1n\Var(N^\pi(n))
       =\sum_{k\in\Z}(1-|k|/n)_+\,\Cov(Y_0,Y_k).
\]
Dominated convergence in the variance sum gives
\begin{equation}
  \frac1n\Var(N^\pi(n))\longrightarrow\Sigma .
  \label{eq:variance-rate}
\end{equation}

The scaled process \(n^{-1/2}M_{\lfloor nt\rfloor}\) is a martingale
with respect to \(\F_{\lfloor nt\rfloor-1}\). Its optional quadratic
covariation matrix is
\(n^{-1}\sum_{j=0}^{\lfloor nt\rfloor-1}D_jD_j^\top\).
At each fixed \(t\) this converges almost surely to \(t\Sigma\)
by ergodicity. The expected maximal jump on any bounded time
interval tends to zero by the maximal bound applied to \(D_j\).
The martingale FCLT \cite[Theorem~2.1(i)]{Whitt2007},
followed by \eqref{eq:max-approximation}, proves the stationary
limit for the integer-block paths.

\paragraph{Step 3. Centered empty-history approximation.}
Proposition~\ref{prop:construction} couples the two processes
through the same innovations after time zero. In this coupling, let
\(d(t)=\E|\lambda^\pi(t)-\lambda^\varnothing(t)|\) for \(t>0\).
The expected contribution to the discrepancy bound from points at
or before zero is
\[
  p(t)=\int_t^\infty G(u)\mu\,\mathrm du .
\]
Taking expectations in \eqref{eq:response}, with \(r=0\),
gives
\begin{equation}
  d(t)\le p(t)+(\Psi*p)(t).
  \label{eq:initial-discrepancy}
\end{equation}
The right side tends to zero by integrability of \(G,\Psi\)
and boundedness of \(p(t)\) with \(p(t)\to0\). This follows for
the convolution by dominated convergence theorem with \(p\) extended
by zero at negative arguments. For the vector of disagreement counts \(C_k=|N^\pi-N^\varnothing|(I_k)\),
the strip identity and the common envelope give
\[
 \E\lVert C_k\rVert\le \int_{I_k}\sum_i d_i(s)\,\mathrm ds\longrightarrow0,
 \qquad
 C_k\le 2\widehat N(I_k).
\]
Set \(U_k=2\lVert\widehat N(I_k)\rVert\). For \(M>0\), split the
second moment at \(\lVert C_k\rVert=M\) and use
\(\lVert C_k\rVert\le U_k\) to obtain
\[
 \E\lVert C_k\rVert^2
 \le M\,\E\lVert C_k\rVert+
     \E[U_k^2\mathbf 1_{\{U_k>M\}}]
 = M\,\E\lVert C_k\rVert+
     \E[U_0^2\mathbf 1_{\{U_0>M\}}].
\]
The last equality uses stationarity of the envelope. For fixed \(M\)
the first term tends to zero as \(k\to\infty\), and the second tends
to zero as \(M\to\infty\) by \eqref{eq:local-moment}. Consequently, for
\[
  W_k=Y_k^\pi-Y_k^\varnothing-\E(Y_k^\pi-Y_k^\varnothing),
  \qquad k\ge0,
\]
centering and the count bound give
\(\lVert W_k\rVert_{L^2}
 \le\lVert Y_k^\pi-Y_k^\varnothing\rVert_{L^2}
 \le\lVert C_k\rVert_{L^2}\to0\).

To control the accumulated centered discrepancy, we apply the
same projection expansion to \(W_k\). This gives
\(W_k=\sum_{\ell\ge0}P_{k-\ell}W_k\) in \(L^2\).
For each fixed \(\ell\), the sequence
\((P_{k-\ell}W_k)_{k\ge0}\) consists of martingale differences
in the shifted filtration. Applying Doob's inequality, the
triangle inequality in \(L^2\), and orthogonality gives
\[
 \frac1{\sqrt n}\left\lVert
    \max_{0\le m\le n}\left\lVert\sum_{k=0}^{m-1}W_k\right\rVert
                 \right\rVert_{L^2}
 \le 2\sum_{\ell\ge0}\left(
       \frac1n\sum_{k=0}^{n-1}\lVert P_{k-\ell}W_k\rVert_{L^2}^2
                     \right)^{1/2}
 \longrightarrow0.
\]
Indeed, the term for each fixed \(\ell\) tends to zero by
Ces\`aro convergence since
\(\lVert P_{k-\ell}W_k\rVert_{L^2}\le\lVert W_k\rVert_{L^2}\).
Each term inside the outer sum is bounded by \(2b_\ell\) by
\eqref{eq:projection-bound}. This transfers the limit to the
integer-block empty-history counts centered at their means.

\paragraph{Step 4. Continuous observation times.}
For either initialization set
\(C^\star(s)=N^\star(s)-\E N^\star(s)\) and
\(U_k=\lVert\widehat N(I_k)\rVert\). For \(T\ge1\), write
\(n=\lfloor T\rfloor\) and \(m=\lfloor nt\rfloor\) for \(t\in[0,1]\).
Since \(0\le Tt-m<2\), all counts on \((m,Tt]\) are dominated
componentwise by \(\widehat N(I_m)+\widehat N(I_{m+1})\). Hence
\[
 \lVert C^\star(Tt)-C^\star(m)\rVert
 \le U_m+U_{m+1}+2\E U_0 .
\]
Taking the supremum gives
\[
 \frac{1}{\sqrt T}\sup_{0\le t\le1}
 \lVert C^\star(Tt)-C^\star(\lfloor nt\rfloor)\rVert
 \le \frac{2}{\sqrt n}\left(\max_{0\le k\le n+1}U_k+\E U_0\right)
 \longrightarrow 0
 \quad\text{in }L^2 .
\]
The convergence follows from Step 1, since \(U_k\) is stationary
and square-integrable by \eqref{eq:local-moment}. The integer-block
process \(n^{-1/2}C^\star(\lfloor nt\rfloor)\) already has the
claimed limit. Multiplying it by \(\sqrt{n/T}\to1\) and using the
uniform error bound proves \eqref{eq:fclt}.

\subsection*{Proof of Proposition~\ref{prop:positive-covariance}}

\paragraph{Step 1. Resampling a finite interval.}
Suppose \(u^\top\Sigma u=0\). In the stationary construction, the
identity \(\Sigma=\E[D_0D_0^\top]\) from the proof of
Theorem~\ref{thm:fclt} gives \(u^\top D_j=0\) almost surely for
every \(j\). Fix an integer \(L\ge2\). Replace the Poisson
innovations on \((0,L]\) by independent copies, sharing the past
up to zero and the innovations after \(L\). Write \(N'\) for the resulting
process and \(Y'_k=N'(I_k)\) for its block counts.

For \(n\ge L-1\), telescoping over \(j\) gives
\[
 \sum_{j=0}^{L-1}\sum_{k=j}^n P_jY_k
 =\sum_{k=0}^n\big(\E[Y_k\mid\F_{L-1}]-\E[Y_k\mid\F_{-1}]\big).
\]
The \(L^2\) distance from the left side to \(\sum_{j=0}^{L-1}D_j\)
is bounded by \(\sum_{j=0}^{L-1}\sum_{k>n}b_{k-j}\to0\) by
Lemma~\ref{lem:projections}. Write \(\F'_{L-1}\) for the primed innovation history up to \(L\).
Given \(\mathcal G_L=\F_{L-1}\vee\F'_{L-1}\), future innovations
are independent of both histories, so for \(k\ge L\)
\[
 \E[Y_k\mid\mathcal G_L]=\E[Y_k\mid\F_{L-1}],\qquad
 \E[Y'_k\mid\mathcal G_L]=\E[Y'_k\mid\F'_{L-1}].
\]
For \(k<L\) the two conditional expectations given
\(\mathcal G_L\) are \(Y_k\) and \(Y'_k\). The shared history
through time zero gives \(\E[Y_k\mid\F_{-1}]=
\E[Y'_k\mid\F_{-1}]\). Thus, denoting the projections for the
primed filtration by \(P'_j\), subtraction yields
\[
 \sum_{j=0}^{L-1}\sum_{k=j}^n (P_jY_k-P'_jY'_k)
 =\sum_{k=0}^{L-1}(Y_k-Y'_k)+
       \sum_{k=L}^n\E[Y_k-Y'_k\mid\mathcal G_L].
\]
The left side converges in \(L^2\) to
\(\sum_{j=0}^{L-1}(D_j-D'_j)\). Its scalar product with \(u\)
vanishes in the limit since both constructions have the same law.
This proves, in \(L^2\),
\begin{equation}
\label{eq:resample-long-block}
 u^\top\sum_{k=0}^{L-1}(Y_k-Y'_k)
 +\lim_{n\to\infty}\sum_{k=L}^n
   u^\top\E[Y_k-Y'_k\mid\mathcal G_L]=0 .
\end{equation}

\paragraph{Step 2. A single-point comparison.}
For \(u_i\ne0\), consider the event
\[
 E_i=\{N_i(1)=1,\ \textstyle\sum_j N_j(L)=1,\
                     \textstyle\sum_j N'_j(L)=0\}.
\]
To compute its probability given \(\F_{-1}\), set
\(U_j(v)=\nu_j+\sum_k\int_{(-\infty,0]}h_{jk}(v-w)N_k(\mathrm dw)\).
The rates for an empty continuation and a continuation with a
single type-\(i\) point at \(s\) are, respectively,
\[
 \lambda_j^0(v)=\phi_j(U_j(v)),\qquad
 \lambda_j^{i,s}(v)=\phi_j(U_j(v)+h_{ji}(v-s))\quad (v>s).
\]
Write \(r^0=\sum_j\lambda_j^0\) and \(r^{i,s}=\sum_j\lambda_j^{i,s}\).
The past envelope gives
\[
 \int_0^L r^0(v)\,\mathrm dv
 \le L\sum_j a_j+
      \sum_{j,k}\int_0^L\int_{(-\infty,0]}
                  G_{jk}(v-w)\,\widehat N_k(\mathrm dw)\,\mathrm dv
 <\infty
 \quad\text{almost surely}.
\]
The last term has finite expectation by stationarity and
integrability of \(G\). Also
\(\int_s^L|r^{i,s}(v)-r^0(v)|\,\mathrm dv\le\sum_j A_{ji}\).
Conditionally on \(\F_{-1}\), the event of no accepted points
through \(v\) is Poisson avoidance below the rates \(\lambda_j^0\).
Its probability is \(\exp(-\int_0^v r^0(w)\,\mathrm dw)\).
The conditional density of the first point being of type \(i\) at
\(s\) is therefore \(\lambda_i^0(s)\exp(-\int_0^s r^0(v)\,\mathrm dv)\).
After this point, the probability of no further point through \(L\)
is \(\exp(-\int_s^L r^{i,s}(v)\,\mathrm dv)\), by the same avoidance
calculation with the updated past. Thus the empty continuation
has probability \(p_0=\exp(-\int_0^L r^0(v)\,\mathrm dv)\).
The probability of the one-point continuation is
\[
 p_i=\int_0^1 \lambda_i^0(s)
       \exp\left\{-\int_0^s r^0(v)\,\mathrm dv
                   -\int_s^L r^{i,s}(v)\,\mathrm dv\right\}\mathrm ds .
\]
The integrals in the exponent are finite
for almost every \(s\), and \(\lambda_i^0(s)\ge\inf_x\phi_i(x)>0\).
Since the two Poisson blocks are independent given the shared past,
we obtain \(\mathbb P(E_i\mid\F_{-1})=p_i p_0>0\).

\paragraph{Step 3. Control of the remaining response.}
On \(E_i\), the first term of \eqref{eq:resample-long-block}
equals \(u_i\). If the point occurs at \(s\in(0,1]\), the discrepancy
through time \(L\) is the unit point measure \(e_i\delta_s\),
where \(e_i\) is the \(i\)th coordinate vector. The forcing in
\eqref{eq:response} with \(r=L\) is then \(G(t-s)e_i\).
Nonnegativity and \(\Psi=G+\Psi*G\) give, on \(E_i\) for almost
every \(t>L\),
\[
 \E[|\lambda(t)-\lambda'(t)|\mid\mathcal G_L]
 \le\left(G(t-s)+\int_L^t\Psi(t-v)G(v-s)\,\mathrm dv\right)e_i
 \le\Psi(t-s)e_i .
\]
Applying the conditional strip identity to each block and summing
gives, for \(n\ge L\),
\begin{align*}
 \left|\sum_{k=L}^n u^\top\E[Y_k-Y'_k\mid\mathcal G_L]\right|
 &\le\lVert u\rVert\sum_{k=L}^n
           \int_k^{k+1}\lVert\Psi(t-s)e_i\rVert\,\mathrm dt\\
 &\le\lVert u\rVert\int_{L-1}^\infty\lVert\Psi(v)\rVert\,\mathrm dv .
\end{align*}
The bound passes to the \(L^2\) limit along an almost surely
convergent subsequence. It is smaller than \(|u_i|\) for
sufficiently large \(L\),
contradicting \eqref{eq:resample-long-block} on an event of
positive probability. Thus every \(u_i\) is zero.

\subsection*{Proof of Proposition~\ref{prop:compensator}}

Write \(\widetilde\Pi_i(\mathrm ds,\mathrm dz)=
\Pi_i(\mathrm ds,\mathrm dz)-\mathrm ds\,\mathrm dz\). Thinning gives
\[
 M_i^\star(t)=\int_{(0,t]\times(0,\infty)}
          \mathbf 1_{\{z\le\lambda_i^\star(s)\}}\,
          \widetilde\Pi_i(\mathrm ds,\mathrm dz),\qquad
 \langle M_i^\star,M_j^\star\rangle(t)
     =\mathbf 1_{\{i=j\}}\int_0^t\lambda_i^\star(s)\,\mathrm ds .
\]
The stochastic integrals are square-integrable by domination of
the rates by the stationary linear envelope. The cross brackets
vanish because distinct components have no simultaneous jumps.
For stationarity, set \(J_{i,k}=\int_k^{k+1}\lambda_i^\pi(s)\,\mathrm ds\).
Birkhoff's theorem gives 
\[
n^{-1}\sum_{k=0}^{n-1}J_{i,k}\to\mu_i,
\qquad
\text{almost surely}.
\]
Write \(V_{i,T}^\star(t)=T^{-1}\langle M_i^\star\rangle(Tt)\).
For \(t\in[0,1]\) and \(n=\lfloor Tt\rfloor\),
\[
 \frac1T\sum_{k=0}^{n-1}J_{i,k}
 \le V_{i,T}^\pi(t)
 \le \frac1T\sum_{k=0}^{n}J_{i,k}.
\]
Both bounds converge to \(t\mu_i\), since \(n/T\to t\) and
Birkhoff's theorem applies to the sums for \(t>0\). At \(t=0\)
the bracket is zero. The monotone brackets converge uniformly
on \([0,1]\) because the limit \(t\mapsto t\mu_i\) is continuous.

For the two initializations coupled through common innovations,
\begin{align*}
 \sup_{0\le t\le1}|V_{i,T}^\pi(t)-V_{i,T}^\varnothing(t)|
 &\le\frac1T\int_0^T|\lambda_i^\pi(s)-\lambda_i^\varnothing(s)|
                      \,\mathrm ds,\\
 \E\sup_{0\le t\le1}|V_{i,T}^\pi(t)-V_{i,T}^\varnothing(t)|
 &\le\frac1T\int_0^T d_i(s)\,\mathrm ds\longrightarrow0,
\end{align*}
where \(d_i(s)=\E|\lambda_i^\pi(s)-\lambda_i^\varnothing(s)|\).
The limit follows from \eqref{eq:initial-discrepancy} and
Ces\`aro convergence. Thus the empty-history brackets have
the same uniform limit in probability. The scaled predictable brackets are
continuous and the scaled martingale jumps are at most
\(T^{-1/2}\) in norm. The martingale FCLT
\cite[Theorem~2.1(ii)]{Whitt2007} gives
\eqref{eq:compensator-fclt}.

\subsection*{Proof of Theorem~\ref{thm:bias}}

\paragraph{Step 1. Upper bound for the centering error.}
By compensation and \eqref{eq:initial-discrepancy}, for \(s\le T\),
\[
  |b(s)|\le\int_0^T d(t)\,\mathrm dt
      \le \left(I+\int_0^\infty\Psi(u)\,\mathrm du\right)
                       \int_0^T p(t)\,\mathrm dt .
\]
By Tonelli's theorem,
\[
 \int_0^T p(t)\,\mathrm dt
   =\int_0^\infty \left(\int_0^T\mathbf 1_{\{t\le u\}}\,\mathrm dt\right)
       G(u)\mu\,\mathrm du
   =Q_T\mu .
\]
Equation~\eqref{eq:resolvent} now proves \eqref{eq:bias-upper}.
Since \((I-A)^{-1}\) and \(\mu\) are fixed, this implies
\[
 \sup_{t\in[0,1]}\frac{\lVert b(Tt)\rVert}{\sqrt T}
 \le C\,\frac{q(T)}{\sqrt T}.
\]
If \(q(T)=o(\sqrt T)\), subtracting the normalized bias from the
actual-mean centered counts preserves their limit in
Theorem~\ref{thm:fclt}.
For the half-moment condition, use
\((u\wedge T)/\sqrt T\le\sqrt u\) and dominated convergence theorem.

\paragraph{Step 2. Matching lower bound.}
For \(t>0\), write
\(S_i^\star(t)=\sum_j\int_{(-\infty,t)}h_{ij}(t-s)N_j^\star(\mathrm ds)\).
In the Picard construction the two initial iterates are zero.
If \(N^{\varnothing,(r)}\le N^{\pi,(r)}\), then nonnegativity
of the kernels and \eqref{eq:lower-slope} give
\[
 0\le S_i^{\varnothing,(r)}(t)\le S_i^{\pi,(r)}(t),
 \qquad
 \phi_i(\nu_i+S_i^{\varnothing,(r)}(t))
 \le \phi_i(\nu_i+S_i^{\pi,(r)}(t)).
\]
Thinning with the same innovations preserves the order for
the next iterates, and it passes to their limits. Since the
empty-history process has no points at nonpositive times,
\[
 S_i^\pi(t)-S_i^\varnothing(t)
 \ge \sum_j\int_{(-\infty,0]}h_{ij}(t-s)N_j^\pi(\mathrm ds).
\]
Applying the lower slope to this input difference yields
\[
   \lambda_i^\pi(t)-\lambda_i^\varnothing(t)
     \ge \ell_i\sum_j\int_{(-\infty,0]}h_{ij}(t-s)\,N_j^\pi(\mathrm ds).
\]
Compensation, stationarity, and Tonelli's theorem give
\begin{align*}
 b_i(T)&=\int_0^T\E[\lambda_i^\pi(t)-\lambda_i^\varnothing(t)]\,\mathrm dt\\
 &\ge \ell_i\sum_j\mu_j\int_0^T\int_t^\infty h_{ij}(u)\,\mathrm du\,\mathrm dt\\
 &=\frac{\ell_i}{L_i}\sum_j\mu_j
            \int_0^\infty(u\wedge T)G_{ij}(u)\,\mathrm du .
\end{align*}
Consequently,
\begin{equation}
  b(T)\ge \diag\left(\ell_i/L_i:1\le i\le d\right)Q_T\mu .
  \label{eq:bias-lower}
\end{equation}
All ratios in \eqref{eq:bias-lower} are positive, and
\(\mu_i\ge\phi_i(\nu_i)>0\) by monotonicity. With
\(\mathbf 1=(1,\ldots,1)^\top\), set
\[
 c=\min_i(\ell_i/L_i)\min_j\mu_j,\qquad
 C=\max_i[\mathbf 1^\top(I-A)^{-1}]_i\max_j\mu_j .
\]
Nonnegativity of each entry of \(Q_T\) then gives the following
comparison from \eqref{eq:bias-lower} and \eqref{eq:bias-upper}
\[
     c\,q(T)\le\sum_{i=1}^d b_i(T)\le C\,q(T),\qquad T\ge0 .
\]
If \eqref{eq:stationary-centering} holds, define the two endpoints
by
\[
 U_T=\frac{N^\varnothing(T)-\E N^\varnothing(T)}{\sqrt T},\qquad
 V_T=\frac{N^\varnothing(T)-T\mu}{\sqrt T}
     =U_T-\frac{b(T)}{\sqrt T}.
\]
Both converge to \(\mathcal N(0,\Sigma)\), using
Theorem~\ref{thm:fclt} for \(U_T\). Tightness gives an \(M<\infty\)
such that for large \(T\) the event
\(\{\lVert U_T\rVert\le M,\lVert V_T\rVert\le M\}\) has positive
probability. Thus the deterministic \(\lVert b(T)\rVert/\sqrt T\)
is at most \(2M\). If \(b(T)/\sqrt T\to b_*\) along a subsequence,
then for every \(w\in\R^d\)
\[
 e^{-w^\top\Sigma w/2}
  =\lim_T\E e^{\mathrm i w^\top V_T}
  =e^{-\mathrm i w^\top b_*}e^{-w^\top\Sigma w/2}
\]
along that subsequence. The Gaussian characteristic function is
nonzero, so \(b_*=0\). Therefore \(b(T)/\sqrt T\to0\), and the
lower bound implies \(q(T)=o(\sqrt T)\).

\subsection*{Proof of Corollary~\ref{cor:power}}

\paragraph{Step 1. Bias and critical drift.}
By the Poisson Laplace functional \cite[Chapter~3]{LastPenrose2018},
\(\E_\pi e^{-S_t}=L\) and
\[
  \E_\varnothing e^{-S_t}
  =\exp\left\{-r\int_0^t f(u)\,\mathrm du\right\}.
\]
Thus
\[
  b_2(T)=a L\int_0^T
       \left(\exp\left\{r\int_t^\infty f(u)\,\mathrm du\right\}-1\right)
       \mathrm dt .
\]
Integrating the asymptotic \(f(u)\sim c u^{-1-\beta}\) gives
\[
  \overline f(t):=\int_t^\infty f(u)\,\mathrm du
      \sim \frac{c}{\beta}t^{-\beta}
  \qquad (t\to\infty).
\]
Since \(e^x-1\sim x\) as \(x\to0\),
\[
  aL\bigl(e^{r\overline f(t)}-1\bigr)
     \sim arL\,\overline f(t)
     \sim \frac{ar c L}{\beta}t^{-\beta}.
\]
Because \(0<\beta<1\), integrating this last asymptotic gives
\[
  b_2(T)\sim \frac{ar c L}{\beta(1-\beta)}T^{1-\beta}
             =K_\beta T^{1-\beta},
\]
which is \eqref{eq:power-bias}. At the critical exponent,
\[
b_2(Tt)/\sqrt T\to K_{1/2}\sqrt t,
\]
for each \(t\in[0,1]\).
The convergence is uniform by monotonicity in \(t\) and
continuity of the limit, so Theorem~\ref{thm:fclt} gives
\eqref{eq:critical-drift}. If \(\beta>1/2\), monotonicity and
\eqref{eq:power-bias} give uniform convergence of the same
normalized bias to zero. If \(\beta<1/2\), the normalized bias
diverges at \(t=1\), whereas the actual-mean centered second
component is tight.

\paragraph{Step 2. Long-run covariance.}
In stationarity, both the variance and the cross-covariance can
be computed by conditioning on the first component. Given \(N_1\),
\(N_2\) is Poisson with intensity \(\lambda_2(t)\).
For \(s\ge0\), the joint Laplace functional of the shots at time
zero and time \(s\) gives
\[
  \E_\pi e^{-S_0-S_s}
   =L^2\exp\left\{r\int_0^\infty f(u)f(u+s)\,\mathrm du\right\}.
\]
To see the exponent, split the driving points into those before
zero and those in \((0,s)\). Their contributions to the negative
logarithm divided by \(r\) are
\[
 \int_0^\infty (1-e^{-h(u)-h(u+s)})\,\mathrm du
       +\int_0^s f(u)\,\mathrm du=2F-J(s),
\]
where
\[
 J(s)=\int_0^\infty f(u)f(u+s)\,\mathrm du .
\]
Consequently
\(\Cov_\pi(\lambda_2(0),\lambda_2(s))=a^2L^2(e^{rJ(s)}-1)\).
Since \(0\le f\le1\), \(J(s)\le F\) and
\[
e^{rJ(s)}-1\le re^{rF}J(s).
\]
Further,
\[
 \int_0^\infty J(s)\,\mathrm ds
    =\int_0^\infty f(u)\int_u^\infty f(v)\,\mathrm dv\,\mathrm du
    =F^2/2 .
\]
This proves integrability of the covariance. Given \(N_1\),
the conditional mean and variance of \(N_2^\pi(T)\) both equal
\(\Lambda_2(T)=\int_0^T\lambda_2(t)\,\mathrm dt\). In particular,
\(\E_\pi\Lambda_2(T)=T\mu_2\). The law of total variance and
stationarity give
\begin{align*}
 \Var_\pi(N_2^\pi(T))
 &=\E_\pi\Lambda_2(T)+\Var_\pi(\Lambda_2(T))\\
 &= T\mu_2+\int_0^T\int_0^T
         \Cov_\pi(\lambda_2(v),\lambda_2(w))\,\mathrm dv\,\mathrm dw\\
 &= T\mu_2+2\int_0^T(T-s)
         \Cov_\pi(\lambda_2(0),\lambda_2(s))\,\mathrm ds .
\end{align*}
Dividing by \(T\) and taking \(T\to\infty\) along the integers,
dominated convergence theorem and \eqref{eq:variance-rate} give
\(\Sigma_{22}\).

For the cross term, \(N_1^\pi(T)\) is measurable given \(N_1\),
so the law of total covariance gives
\[
 \Cov_\pi(N_1^\pi(T),N_2^\pi(T))
 =\Cov_\pi(N_1^\pi(T),\Lambda_2(T)).
\]
The Mecke formula \cite[Chapter~4]{LastPenrose2018} gives the
covariance of \(N_1^\pi(T)\) and this mean as
\[
  r\int_0^T\int_s^T aL f(t-s)\,\mathrm dt\,\mathrm ds
  =arL\int_0^T (T-u)f(u)\,\mathrm du .
\]
Here an added type-1 point at \(s<t\) increases
\(\lambda_2(t)\) by \(a e^{-S_t}f(t-s)\), whose mean is
\(aL f(t-s)\). Dividing the cross term by \(T\) and taking the
limit gives the stated \(\Sigma_{12}\). The first component is
homogeneous Poisson, so \(\Sigma_{11}=r\).
Finally, \(e^x-1\ge x\) and
\(\int_0^\infty\int_0^\infty f(u)f(u+s)\,\mathrm du\,\mathrm ds=F^2/2\)
give 
\[
\Sigma_{22}\ge\mu_2+a^2L^2rF^2.
\]
Hence
\[
\det(\Sigma)\ge r\mu_2>0.
\]

\begingroup
\small
\let\originalbibliography\thebibliography
\renewcommand{\thebibliography}[1]{%
  \originalbibliography{#1}%
  \setlength{\itemsep}{0pt}%
  \setlength{\parsep}{0pt}%
}
\bibliographystyle{alpha}
\bibliography{bibtex}
\endgroup

\end{document}